\documentclass[11pt]{article}
\usepackage[margin=1in]{geometry}
\usepackage{amsmath,amssymb,amsthm,booktabs,graphicx,listings,xcolor}
\usepackage[hidelinks]{hyperref}
\newtheorem{theorem}{Theorem}\newtheorem{lemma}[theorem]{Lemma}\newtheorem{proposition}[theorem]{Proposition}\newtheorem{corollary}[theorem]{Corollary}

\theoremstyle{remark}\newtheorem{remark}[theorem]{Remark}
\title{Infinitely Many $C^1$ Cubic Spline Spaces Have \\ Their Dimensions Exceed Schumaker's Lower Bounds}
\author{Ming-Jun Lai\\[2pt] \small Department of Mathematics\\ \small University of Georgia\\ \small Athens, GA 30602, USA
\and Jayant Parashar\\[2pt] \small Valfinity\\ \small \url{https://valfinity.com}}
\date{December 18, 2026}
\begin{document}\maketitle
\begin{abstract}
Schumaker's lower bound for the dimension of the  space $S^1_3$ of $C^1$ cubic splines on a triangulation $\triangle$ is 
not always attained: Wu and Deng, and then Potu, each gave a triangulation $\triangle_{WD}$ and $\triangle_{P}$, 
respectively, such that the dimension of the $C^1$ cubic spline space $S^1_3(\triangle)$ over 
$\triangle=\triangle_{WD}$ or $\triangle=\triangle_P$ exceeds the lower bound. We now report that such counterexamples are 
widespread in the following three aspects: (1) we first present a  triangulation  
$\triangle_{LS}$ with 16 triangles and 11 vertices such that the dimension of $S^1_3(\triangle_{LS})$ exceeds the Schumaker's lower bound by 
1. That is, $\triangle_{LS}$ has a smaller number of triangles than $\triangle_{WD}$ and $\triangle_{P}$,
(2) Next we have a parametric family of triangulations $\triangle_{LS2}$ with 18 triangles and 13 vertices and the spline 
space $S^1_3(\triangle_{LS2})$ exceeds the lower bound. It is a variation of the Wu-Deng triangulation and the parameter ranges from
two open intervals, with one exceptional value, and hence, the  family has infinitely many triangulations; 
(3) Finally, we have a constructive method to have a counterexample over any polygonal domain $\Pi_n$ with $n$ being the number of sides. 
In particular, we found a counter example such that the dimension of $C^1$ cubic spline space has a dimension exceeding the lower bound by 2. All these classes of triangulations 
are found by using Claude Code with the model Claude Opus 5.5, while the authors checked these examples very carefully to make sure that they are indeed correct.
The main algebraic steps are checked in Lean 4 with Mathlib, and all examples are confirmed in exact arithmetic.
\end{abstract}

\section{Introduction}
For a triangulation $\triangle$ of a polygonal domain $\Omega\subset\mathbb R^2$, let
$S^r_d(\triangle)=\{s\in C^r(\Omega): s|_t\in\mathcal P_d \text{ for every } t\in\triangle\}$.
Let $V_I$, $E_I$ be the numbers of interior vertices and interior edges, and let $\sigma$ be the number of \emph{singular} interior vertices, i.e.\ interior vertices whose incident edges lie on exactly two lines. 
In 1970's, Strang in \cite{Str74} studied the approximation of finite elements and $C^1$ elements over triangulation and raised a 
conjecture on the dimension of $C^1$ cubic spline spaces.  It turns out that the dimension of $C^1$ cubic spline spaces is indeed
difficult to determine.  In \cite{Sch79,Sch84}, Schumaker studied the dimension problems more precisely and presented  upper and 
lower bounds for the dimension. For a simply connected domain, Schumaker's lower bound (cf. \cite{Sch79}) is 
\begin{equation}\label{eq:LB}
\dim S^1_3(\triangle)\ \ge\ \mathrm{LB}(\triangle):=10+3E_I-7V_I+\sigma = 3V_B+2V_I+1+\sigma.
\end{equation}
Using $V-E+N=1$ and $E_I=3V_I+V_B-3$, this equals $2V+2E-3N+1+\sigma$ in terms of the numbers $V,E,N$ of vertices, edges and triangles. 
We call $\dim S^1_3(\triangle)-\mathrm{LB}(\triangle)$ the \emph{excess} of $\triangle$, so a counterexample is a triangulation with positive excess.
In \eqref{eq:LB}, Billera~\cite{Bil88} proved that lower bound equality holds for generic vertex positions. For the degree $d\ge3r+2$ with 
smoothness $r\ge 1$, the dimension formula holds for all triangulations~\cite{Hon91}. For $d=3r+1$ it was proved for $C^1$ quartics by 
Alfeld, Piper and Schumaker~\cite{APS87}, under an additional condition for general $r$ in~\cite{AS90}, and recently for all triangulations 
and all $r$~\cite{WD26b}. So for $r=1$ the cubics are the first degree below the range, and for them we do not know whether the equality always holds; see the 
monograph~\cite{LS07} for a survey before 2007. For $C^1$ cubics, equality is known for many classes of triangulations; 
for instance, Jakli\v{c} and Kozak~\cite{JK05} proved it when there are no collinear edges at interior vertices and the vertex degrees 
are small. 
Whether equality always holds for nondegenerate triangulations was a long-standing open question since 1974.

In 2026 this question was answered in the negative. Wu and Deng~\cite{WD26} exhibited a one-parameter family $\triangle_{WD}$ in which the 
central vertex moves along a line, $v_7=(t,0)$, and showed $\dim S^1_3(\triangle_{WD})=33=\mathrm{LB}$ for all admissible $t$ except 
$t=\frac15$ (a genuine counterexample, $\dim=34>33$ which is the lower bound(LB) in (\ref{eq:LB}), $\sigma=0$) and 
$t=\frac3{83}$ (where $\sigma=1$ and $\dim=34=\mathrm{LB}$). More recently, Potu~\cite{Pot26} gave a $D_3$-symmetric counterexample with 
$\dim=41>40$ and no collinear edges at any vertex. Zheng, Deng and Wu~\cite{ZDW26} let the central vertex of the Wu--Deng triangulation 
range over the whole admissible quadrilateral and proved that the dimension equals 33 there except at two isolated points: at 
$(\frac3{83},0)$, where $\sigma=1$ accounts for the jump, and at $(\frac15,0)$, the only position where the dimension exceeds the lower 
bound. They also found exceptional sets of positive dimension (a line segment, and a symmetry axis) for $S^r_{2r+1}$ with $r\ge2$.

Thus, to our knowledge, in each existing $C^1$ cubic spline space construction the counterexample is a single point (Potu) or an isolated point of the family considered (Wu--Deng, Zheng--Deng--Wu). A few  natural questions arise: how common are counterexamples, if there exists  any counter example using a less number of triangles than the two existing counter examples $\triangle_{WD}$ and $\triangle_P$, if we can have a counterexample over
any polygonal domain, if there are infinitely many counterexamples, and if the dimension of a $C^1$ cubic spline space
can exceed the LB more than 1. 

In this paper, we use Claude code tool to explore these questions. It found the following three classes. 
\begin{itemize}
\item[(1)] We first present a  triangulation  
$\triangle_{LS}$ with 16 triangles and 11 vertices such that the dimension of $S^1_3(\triangle_{LS})$ exceeds the Schumaker's lower bound by 
1. That is, $\triangle_{LS}$ has a smaller number of triangles than the two existing triangulations $\triangle_{WD}$ and $\triangle_{P}$,
\item[(2)] Next we have a parametric family of triangulations $\triangle_{LS2}$ with 18 triangles and 13 vertices and the spline 
space $S^1_3(\triangle_{LS2})$ exceeds the lower bound. It is a variation of the Wu-Deng triangulation and the parameter ranges from
two open intervals and hence, the  family has infinitely many triangulations such that the $C^1$ cubic spline spaces over
these triangulations have their dimension equal to 34 which is bigger than the lower bound for all parameter values except one; 
\item[(3)] Finally, we have a constructive method called cyclic construction to have a counterexample over any polygonal domain $\Pi_n$ with $n$ being the number of sides.  Using a nested cyclic construction, we are able to find a concrete 
example that the $C^1$ cubic spline space has its dimension equal to LB+2. In general, we can have
a $C^1$ cubic spline space with dimensionality $\ge $ LB+k for all $k\ge 1$. 
\end{itemize}

We use the following three sections to explain these examples. In each section, we shall explain how to 
generate such examples. The proofs use one tool based on a theory developed in \cite{Qiu26}, weights on 
the interior edges, which is explained in Appendix~\ref{sec:stress}; the examples themselves can be 
checked without it. A significance of the study in this paper shows that the dimension is not only 
dependent on the number of vertices, number of edges, number of triangles, and number of $\sigma$, but
also dependent on something else, e.g. geometry of the locations of vertices. 

\section{A counterexample with 16 triangles}\label{sec:t16}
We first give a  counterexample 
using the smallest number of triangles we know, and then explain how to find it by replacing triangles in the Wu--Deng triangulation. 

\begin{figure}
    \centering
\includegraphics[width=1\linewidth]{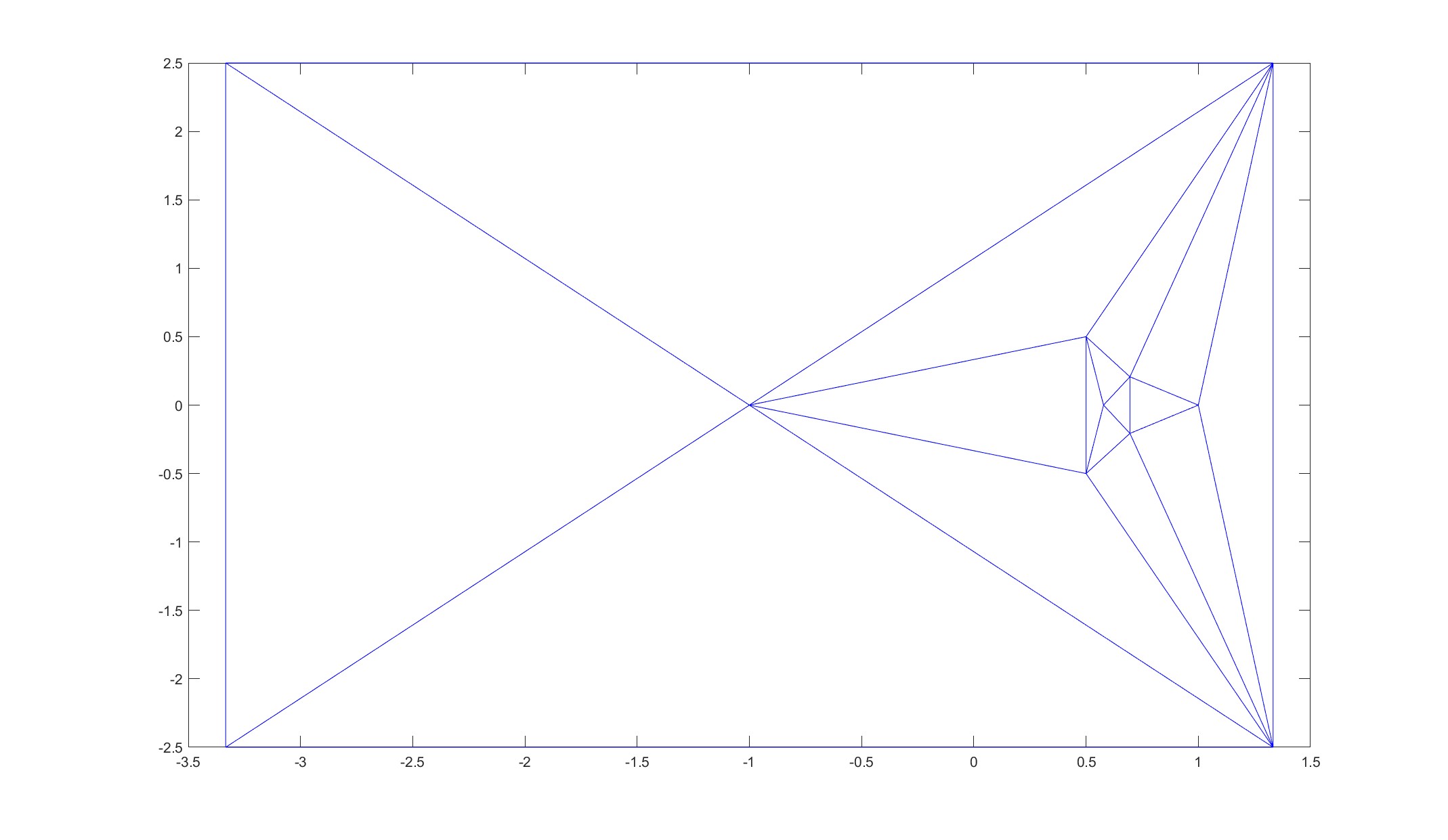}
    \caption{A Simpler Counter Example to Schumaker's Lower Bound}
    \label{LSex1}
\end{figure}

Let 
\begin{gather*}
v_1=(-1,0),\ v_2=(\tfrac12,\tfrac12),\ v_3=(\tfrac{185}{266},\tfrac{55}{266}),\ v_4=(1,0),\ v_5=(\tfrac{185}{266},-\tfrac{55}{266}),\ v_6=(\tfrac12,-\tfrac12),\\
v_7=(\tfrac{4351}{7530},0),\ v_8=(\tfrac43,\tfrac52),\ v_9=(-\tfrac{10}3,\tfrac52),\ v_{10}=(-\tfrac{10}3,-\tfrac52),\ v_{11}=(\tfrac43,-\tfrac52)
\end{gather*}
be 11 vertices and let 
\begin{gather*}
(1,2,6),\ (2,3,7),\ (3,5,7),\ (3,4,5),\ (5,6,7),\ (6,2,7),\ (8,1,2),\ (8,2,3),\\
(8,3,4),\ (11,4,5),\ (11,5,6),\ (11,6,1),\ (1,8,9),\ (1,9,10),\ (1,10,11),\ (4,11,8).
\end{gather*}
be the list of 16 triangles. We use $\triangle_{LS}$ to denote this triangulation which has 16 triangles and $11$ vertices.  See Figure~\ref{LSex1}.
It is a valid triangulation of the rectangle $[-\frac{10}3,\frac43]\times[-\frac52,\frac52]$ with $\sigma=0$ as shown in Figure~\ref{LSex1},
and we find that 
\[ \dim S^1_3(\triangle_{LS})=28>27=\mathrm{LB}(\triangle_{LS}). \]
We checked the above two numbers exactly with three formulations (direct, Bernstein--B\'ezier, cofactor).  For example, we use
the following MATLAB commands based on Bernstein--B\'ezier formulation.
\begin{verbatim}
 V=[-1 0;1/2 1/2;185/266 55/266;1 0;185/266 -55/266; ...
    1/2 -1/2;4351/7530,0;4/3 5/2; ...
    -10/3 5/2;-10/3 -5/2;...
    4/3 -5/2];
T=[1,2,6; 2,3,7;  3,5,7; 3,4,5; 5,6,7; 6,2,7; 8,1,2; ...
    8,2,3; 8,3,4; 11,4,5; 11,5,6; 11,6,1; 1,8,9; 1,9,10; 1,10,11; 4,11,8];
T=mkcc(V,T);
d=3;r=1;
 H=smoothness(V,T,d,r);H=full(H); 
 n=size(V,1); I=[1:n]; 
 [E,TE,TV,EV,B] = tdata(V,T);
 I=setdiff(I,B); 
 Vi=V(I,:); Vb=V(B,:);
 D=3*size(Vb,1)+2*size(Vi,1)+1;%based on Schumaker's lower bound.
 r=rank(H); [n,m]=size(H);
 disp(['Schumakers lower bound',' and the True Dim'])
 [D,m-r]   
\end{verbatim}
For a direct formulation, we used the following Python code. 
It uses only the standard library and exact fractions. On each triangle the spline is a cubic with 10 coefficients, and each of the 22 interior edges gives 7 conditions, so the matrix $B$ has size $154\times160$.
\begin{lstlisting}
from fractions import Fraction as F

V = [(-1,0), (F(1,2),F(1,2)), (F(185,266),F(55,266)), (1,0), (F(185,266),F(-55,266)),
     (F(1,2),F(-1,2)), (F(4351,7530),0), (F(4,3),F(5,2)), (F(-10,3),F(5,2)),
     (F(-10,3),F(-5,2)), (F(4,3),F(-5,2))]
T = [(1,2,6),(2,3,7),(3,5,7),(3,4,5),(5,6,7),(6,2,7),(8,1,2),(8,2,3),
     (8,3,4),(11,4,5),(11,5,6),(11,6,1),(1,8,9),(1,9,10),(1,10,11),(4,11,8)]
T = [tuple(i - 1 for i in t) for t in T]                     # Python counts from 0
MONO = [(i, d-i) for d in range(4) for i in range(d+1)]        # x^i y^j, i+j <= 3

def value(x, y):                                               # monomials at (x,y)
    return [x**i * y**j for i, j in MONO]
def slope(x, y, n):                                            # normal derivatives at (x,y)
    return [n[0]*(i*x**(i-1)*y**j if i else 0) + n[1]*(j*x**i*y**(j-1) if j else 0)
            for i, j in MONO]

edges = {}                                                     # edge -> its triangles
for t, tri in enumerate(T):
    for k in range(3):
        edges.setdefault(tuple(sorted((tri[k], tri[k-1]))), []).append(t)
inner = {e: ts for e, ts in edges.items() if len(ts) == 2}
boundary = {v for e, ts in edges.items() if len(ts) == 1 for v in e}

B = []                                                         # 7 conditions per interior edge
for (u, w), (s, t) in inner.items():
    (x0, y0), (x1, y1) = V[u], V[w]
    at = lambda c: (F(x0) + c*(x1-x0), F(y0) + c*(y1-y0))
    conds  = [value(*at(F(k,3))) for k in range(4)]            # the two cubics agree
    conds += [slope(*at(F(k,2)), (y0-y1, x1-x0)) for k in range(3)]  # and their slopes
    for c in conds:
        row = [F(0)] * (10*len(T))
        row[10*s:10*s+10] = c
        row[10*t:10*t+10] = [-z for z in c]
        B.append(row)

def rank(M):                                                   # exact Gaussian elimination
    r = 0
    for c in range(len(M[0])):
        p = next((i for i in range(r, len(M)) if M[i][c]), None)
        if p is None: continue
        M[r], M[p] = M[p], M[r]
        for i in range(r+1, len(M)):
            if M[i][c]:
                f = M[i][c] / M[r][c]
                M[i] = [a - f*b for a, b in zip(M[i], M[r])]
        r += 1
    return r

VI = len(V) - len(boundary)
print("size of B:", len(B), "x", len(B[0]))
print("lower bound:", 10 + 3*len(inner) - 7*VI)                # no singular vertex here
print("dimension:  ", 10*len(T) - rank(B))
\end{lstlisting}
The output is the lower bound 27 and the dimension 28.

Next let us explain how we found it.  
Take the Wu--Deng triangulation $\triangle_{WD}$ (Section~\ref{sec:found}) and replace their three triangles $(4,11,12)$, $(4,12,13)$ and $(4,13,8)$ at the hub $v_4$ 
by the single triangle $(4,11,8)$. The result $\triangle_{LS}$ has 11 vertices, 16 triangles, a quadrilateral boundary $v_8v_9v_{10}v_{11}$, and $V_I=7$, $E_I=22$; the vertex $v_4$ becomes an interior vertex of degree 4. The triangles are those listed above, and the vertices have new positions. The dimension was also checked 
with the stress count of Proposition~\ref{prop:stress}. Moving $v_7$ by $\frac1{1000}$ gives $27$, and deleting any of the four boundary 
triangles gives a triangulation without excess.  It was found by a numerical search over the realizations of chordless disc triangulations 
with at most 18 triangles, with a stress (see Appendix~\ref{sec:stress}) that is antisymmetric under a reflection, followed by an exact rational solution. That search, 
which is numerical and not exhaustive, found no counterexample with fewer than 16 triangles. So $\triangle_{LS}$ is the smallest 
counterexample we know; the earlier ones have 18 (Wu--Deng) and 31 (Potu) triangles.  

\section{The conic family}
\subsection{How the family was found}\label{sec:found} 
\begin{figure}
    \centering
    \includegraphics[width=0.5\linewidth]{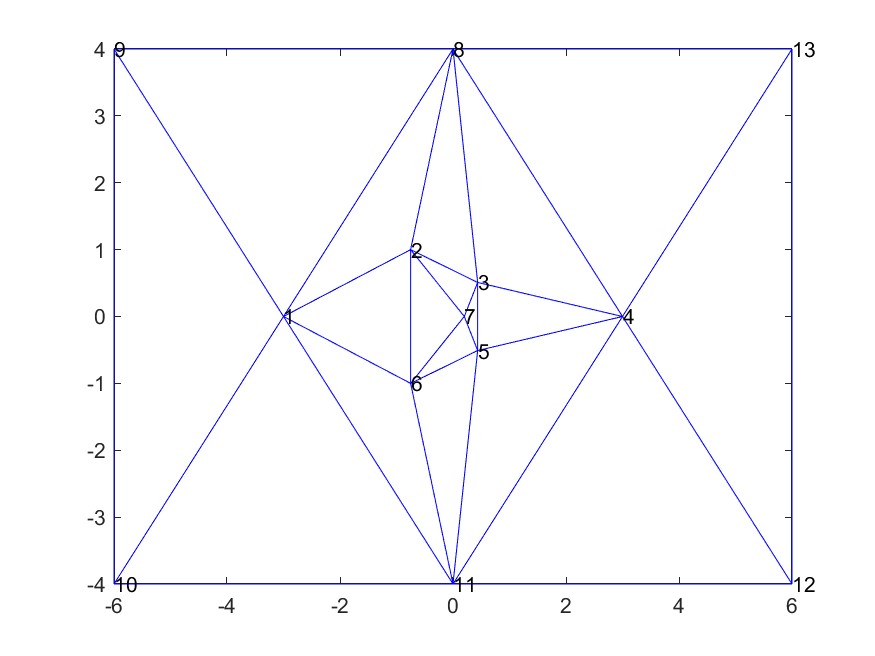}
    \caption{The Wu-Deng Triangulation $\triangle_{WD}$}
    \label{WD}
\end{figure}

Let us start with the Wu-Deng example $\triangle_{WD}$ as shown in Figure~\ref{WD} with 13 vertices and 18 triangles. 
The seven interior vertices are
$$
v_1 = (-3,0), v_2 = (-3/4,1), v_3 = (a,b), v_4 = (3,0), v_5 = (a, -b), v_6 = (-3/4,-1), v_7 = (x,y),
$$
with $(a,b) = (24/55, 28/55)$ and $(x,y) = (t,0)$. The six boundary vertices form the rectangle
shaped hexagon $v_8 = (0,4), v_9 = (-6,4), v_{10} = (-6,-4), v_{11} = (0,-4), v_{12} = (6,-4), v_{13} = (6,4).$ 
The triangles are 
\begin{gather*}(1,2,6), (2,3,7), (3,5,7), (3,4,5), (5,6,7), (6,2,7), (8,1,2), (8,2,3), (8,3,4),
\\ (11,4,5), (11,5,6), (11,6,1), (1,8,9), (1,9,10), (1,10,11), (4,11,12), (4,12,13), (4,13,8).\end{gather*}
A quick analysis of the Wu-Deng triangulation $\triangle_{WD}$ shows the following layers. 
\begin{itemize}
\item Central cell. $v_7$ has degree 4 and is joined to the quadrilateral $v_2, v_3, v_5, v_6$. This is the only
interior vertex of degree 4, so it is the only one that can be singular.
\item Inner ring. The quadrilateral is closed by the triangles $(1,2,6)$ on the left and $(3,4,5)$ on the
right. The interior vertices $v_1,...,v_7$ have degrees (6,5,5,6,5,5,4).
\item Outer ring. $v_8$ and $v_{11}$ are joined to the upper chain $v_1,v_2,v_3,v_4$ and the lower chain 
$v_1,v_6,v_5,v_4$. The two hubs $v_1,v_4$ each carry three outer triangles to the corners.
\end{itemize}
The counts are $V = 13, E = 30, N = 18, V_I = 7, E_I = 24$, so LB $= 10+72 -49 + \sigma = 33+\sigma$.
The vertex data are symmetric under $y \mapsto -y$ whenever $v_5$ is the mirror image of $v_3$ and $v_7$ lies on
the x-axis.

In Wu-Deng construction only the central vertex $v_7$ moves, and the
dimension exceeds the lower bound only at a single isolated position. In our construction, we let the mirror pair of
interior vertices $v_3= (a,b)$ and $v_5=(a,-b)$ move as well. For example, 
consider $a=\frac{24}{55}$ and $b=\frac{28}{55}$ and let $v_7=(x,y)$ be free.  Consider the co-factor formulation and write down
the linear system $A$. Across each interior edge $e$ the two cubic pieces differ by $\ell_e^2q_e$, where $\ell_e$ is a linear polynomial that vanishes on $e$ and $q_e$ is an unknown linear polynomial with 3 coefficients. Around each interior vertex the signed sum of the terms $\ell_e^2q_e$ has to vanish. This sum is a cubic polynomial, so each interior vertex gives 10 equations. With 24 interior edges and 7 interior vertices, $A$ has size $70\times72$, and 
\[ \dim S^1_3=10+72-\operatorname{rank}A . \]
The generic rank of $A$ is 49, which gives the dimension 33. The dimension is 34 exactly when the rank is 48.

The 12 columns of $A$ belonging to the four edges at $v_7$ are the 
only ones that depend on $(x,y)$. We eliminate the constant block through its left null space; this leaves a $13\times12$ matrix $M(x,y)$ 
with quadratic entries and generic rank 8. We split $M$ into 10 local rows $L$ (rank 7) and 3 global rows $G$. Then 
$\operatorname{rank}M=7+\operatorname{rank}(GK)$, where $K$ is a polynomial basis of $\ker L$ given by Cramer's rule. A Gr\"obner basis of 
$GK=0$, together with separate checks on the lines where $K$ degenerates, shows that $\operatorname{rank}A<49$ at an admissible $v_7$ 
exactly at $(\frac15,0)$ and $(\frac3{83},0)$. This independently confirms~\cite[Thm.~3.1]{ZDW26}.

Moving only $a$, or only $b$, destroys the jump of the dimensionality. However, a numerical continuation in $(x,a,b)$ keeps the 49th singular value of $A$ at 
about $10^{-17}$ along a curve. The projection of this curve to $(a,b)$ fits the conic $\mathcal C$: 
\begin{equation}
    b^2-\frac{5}{12}ab -\frac{1}{9}a^2 - \frac{9}{4}b+1 = 0. 
\end{equation}
In this situation, 
the smallest singular value of the 
conic fit is $3\cdot10^{-14}$, and the next is $2\cdot10^{-5}$. $\mathcal C$ passes through $v_2$. Intersecting $\mathcal C$ with the line through $v_2$ of slope $m$ gives the rational parametrization
\[ a(m)=\frac{3(9m^2-3m-4)}{-36m^2+15m+4},\qquad b(m)=\frac{135m^2-24m-16}{4(36m^2-15m-4)}, \]
\[ x^*(m)=-\frac{1071m^2-120m-272}{1083m^2-216m-80}. \]
Here $x^*$ was found by exact rational interpolation: it was fitted on 5 values and confirmed exactly on 13 further values. The Wu--Deng 
example is $m=-\frac{12}{29}$. For example, $m=-\frac12$ gives $v_3=(\frac3{50},\frac{119}{200})$ and $v_7=(-\frac{223}{1195},0)$, and 
$m=\frac45$ gives $v_3=(\frac3{11},\frac{20}{11})$ and $v_7=(-\frac{31}{43},0)$. Up to this point we still do not
know that the family can lead to
our desired examples. We are 
now ready to show the following 
Theorem~\ref{thm:main}.

\subsection{Main theorem}
\begin{theorem}\label{thm:main}
Let $\triangle_{LS2}$ be the Wu--Deng triangulation with $v_3=(a(m),b(m))$, $v_5=(a(m),-b(m))$ and $v_7=(x^*(m),0)$. Then:
\begin{enumerate}
\item $\triangle_{LS2}$ is a valid triangulation exactly for $m\in I\cup J$, where $I$ and $J$ are two open intervals given below:
\[ I=\big(-\tfrac{28+128\sqrt6}{345},-\tfrac4{15}\big)\approx(-0.990,-0.267),\qquad J=\big(\tfrac{28}{39},\tfrac{128\sqrt6-28}{345}\big)\approx(0.718,0.828); \]
\item $\dim S^1_3(\triangle_{LS2})=34$ for \emph{every} $m\in I\cup J$;
\item $\sigma(\triangle_{LS2})=0$ for all $m\in I\cup J$ except the single real root $\rho\approx-0.5677$ (in $I$) of $19251m^3-10404m^2-5232m+3904$.
\end{enumerate}
Hence $\dim S^1_3(\triangle_{LS2})=34>33=\mathrm{LB}$ for all $m\in(I\cup J)\setminus\{\rho\}$, while at $m=\rho$ the bound is attained: $\dim S^1_3(\triangle_{LS2})=34=\mathrm{LB}$.
\end{theorem}
\begin{proof}
Part (2) uses the edge weights of Appendix~\ref{sec:stress}.

(1) The boundary hexagon $v_8\dots v_{13}$ is fixed. A disk triangulation whose triangles all keep the orientation pattern of a valid embedding, with a fixed simple boundary, is itself an embedding (degree argument). The signed areas of the 18 triangles are rational functions of $m$. Between consecutive real roots and poles their signs are constant, and they match the pattern at $m=-\frac12$, which is valid, exactly on $I$ and $J$.

(2) By Proposition~\ref{prop:stress} we must show $\dim\Sigma(\triangle_{LS2})=1$. Put
\[ \nu=19251m^3-10404m^2-5232m+3904,\quad \eta=621m^3-486m^2+192m+32,\quad \kappa=1035m^2+168m-848 . \]

\emph{Existence.} The weights in Table~\ref{tab:stress}, continued to the lower half by $x_{\bar e}=-x_e$, where $\bar e$ is the mirror image of $e$, satisfy~\eqref{eq:stress} identically in $m$. In particular, the two edges $v_2v_6$ and $v_3v_5$ that cross the axis have weight $0$. The boundary vertices $v_9,v_{10},v_{12},v_{13}$ have only one interior edge each, and still the weight there is not zero. This is possible because $v_1$ is the midpoint of $v_8v_{10}$ and of $v_9v_{11}$, and $v_4$ that of $v_8v_{12}$ and of $v_{11}v_{13}$; hence $K_{91}=K_{10,1}=K_{12,4}=K_{13,4}=0$. The weight $x_{37}$ has no zero in $I\cup J$: the roots of its linear factors are $\frac{12}{19},\frac{20}{69}\notin I\cup J$, and $\eta$ has fixed sign on $I$ and on $J$, as one sees by expanding it at $-\frac4{15}$ and at $\frac{28}{39}$. So $\dim\Sigma\ge1$ for every $m\in I\cup J$.

\emph{Uniqueness.} Let $x$ be a stress. The 18 triangle equations express all weights through
\[ y_1=x_{67},\quad y_2=x_{38},\quad y_3=x_{5,11},\quad y_4=x_{6,11},\quad y_5=x_{1,10},\quad y_6=x_{4,13}. \]
The load at $v_1$ gives $y_2+y_3=0$ and then $y_4=4y_5$. With this, the constant part and the first component of the load at $v_{11}$, multiplied by factors that do not vanish on $I\cup J$, become
\begin{align*}
-32(36m^2-15m-4)\,y_2-2(39m-28)(75m-44)\,y_5+9(m-4)(19m-12)\,y_6&=0,\\
32(9m^2-3m-4)\,y_2+2(39m-28)(21m-20)\,y_5+9(m-4)(19m-12)\,y_6&=0 .
\end{align*}
Subtracting gives the first of the two formulas
\[ y_2=-\frac{2(39m-28)}{15m+4}\,y_5,\qquad y_6=-\frac{2(9m-4)(39m-28)}{3(15m+4)(19m-12)}\,y_5, \]
after division by $(3m-2)(15m+4)$, and the second follows. Finally the second component of the load at $v_7$ gives, again up to a factor that does not vanish on $I\cup J$,
\begin{equation}\label{eq:p}
\nu\,y_1=\frac{2(9m-4)(69m-20)\,\kappa}{15m+4}\,y_5 .
\end{equation}
The numbers $4,\frac23,-\frac4{15},\frac{12}{19},\frac49,\frac{20}{69}$ are not in $I\cup J$, and the roots of $\kappa$ are the outer end points of $I$ and $J$. So all divisions are allowed, and the coefficient of $y_5$ in~\eqref{eq:p} is not zero. If $\nu(m)\ne0$, then $y_5$ determines $y_1$ and hence $x$. If $\nu(m)=0$, then $y_5=0$, so $y_2=y_3=y_4=y_6=0$, and $y_1$ determines $x$. In both cases $\dim\Sigma\le1$.

(3) Only $v_7$ has degree 4, and only a degree-4 vertex can be singular. It is singular iff both pairs of opposite edges are collinear. The two collinearity conditions have the common factor $(15m+4)(19251m^3-10404m^2-5232m+3904)$, whose only root in $I\cup J$ is $\rho$.
\end{proof}

\begin{table}[ht]\centering\small
\begin{tabular}{ll@{\qquad}ll}\toprule
edge & weight & edge & weight\\\midrule
$v_1v_2$ & $9(15m+4)(19m-12)\nu$ & $v_1v_8$ & $3(15m+4)(19m-12)\nu$\\
$v_2v_3$ & $6(19m-12)(69m-20)\nu$ & $v_2v_8$ & $-12(15m+4)(19m-12)\nu$\\
$v_3v_4$ & $32(3m-2)(39m-28)\nu$ & $v_3v_8$ & $-6(19m-12)(39m-28)\nu$\\
$v_2v_7$ & $-6(9m-4)(19m-12)(69m-20)\kappa$ & $v_4v_8$ & $2(9m-4)(39m-28)\nu$\\
$v_3v_7$ & $-96(19m-12)(69m-20)\eta$ & $v_1v_9$ & $-3(15m+4)(19m-12)\nu$\\
$v_2v_6,\ v_3v_5$ & $0$ & $v_4v_{13}$ & $-2(9m-4)(39m-28)\nu$\\\bottomrule
\end{tabular}
\caption{The stress of $\triangle_{LS2}$. The mirror image of an edge has the opposite weight.}\label{tab:stress}
\end{table}

\begin{remark}[The exceptional parameter]\label{rem:rho}
At $m=\rho$ we have $\nu=0$, and Table~\ref{tab:stress} shows what happens: all weights vanish except those of the four edges at $v_7$. The global stress degenerates into the stress of the singular vertex $v_7$. So $\rho$ is special only because the one extra dimension is then counted by $\sigma$; the dimension itself does not change. The cofactor matrix $A$ of Section~\ref{sec:found} therefore has rank exactly $48$ on all of $I\cup J$. Its rank does drop further, for example at $m=\frac{20}{69}$ and $m=\frac{28}{39}$ (rank 47), at $m=4$ (rank 46) and at the end point $m=-\frac4{15}$ of $I$ (rank 44, where $v_3=v_5$), but at all such points the triangulation is degenerate.
\end{remark}
\begin{remark}[Projective maps]
Since $\dim S^1_3$ is invariant under affine maps~\cite[Rem.~3.3]{Pot26}, and more generally under projective maps that keep the domain in the affine plane (homogenize to the cone over $\triangle$, on which an invertible linear map of $\mathbb R^3$ preserves homogeneous degree and smoothness), any single counterexample trivially gives an eight-parameter family of projective images. Our curve is of a different kind: $v_1,v_2,v_4,v_6$, no three of which are collinear, stay fixed, and the only projective map fixing four such points is the identity. So distinct members are not projectively equivalent as labeled triangulations. A relabeling by the left--right combinatorial symmetry ($v_1\leftrightarrow v_4$, $v_2\leftrightarrow v_3$, $v_5\leftrightarrow v_6$) does not help either: the boundary forces the map to be $x\mapsto-x$, which would put $v_3$ at $(\frac34,1)\notin\mathcal C$.
\end{remark}
\begin{remark}
We also have an independent proof of $\dim S^1_3(\triangle_{LS2})\ge34$ that does not use stresses. After scaling by a common denominator the entries of $A$ have degree $\le16$ in $m$, so the $49$-minors have degree $\le784$, and we checked $\operatorname{rank}A\le48$ exactly at 785 integers.
\end{remark}

\begin{figure}[t]\centering
\includegraphics[width=\textwidth]{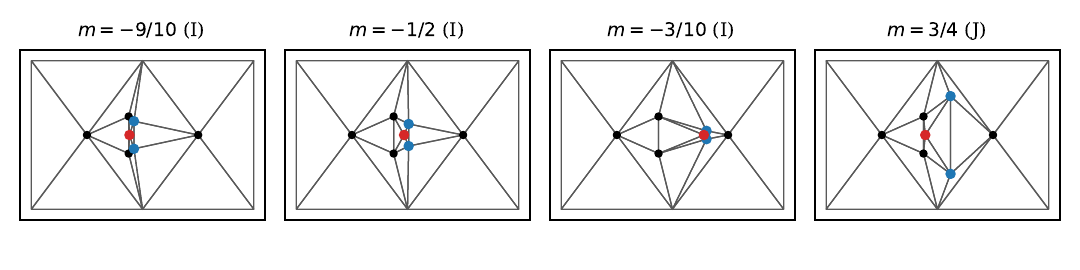}
\caption{Four members of the family $\triangle_{LS2}$; each has $\dim S^1_3=34$ and $\mathrm{LB}=33$.}\label{fig:members}
\end{figure}

\begin{figure}[t]\centering
\includegraphics[width=\textwidth]{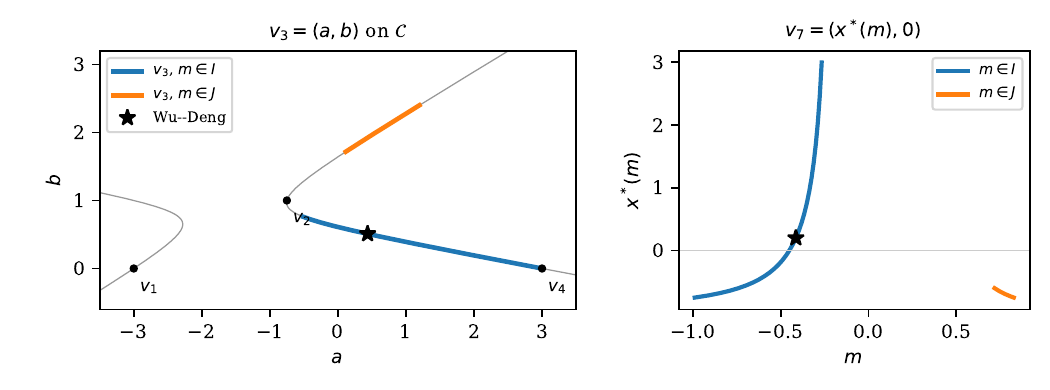}
\caption{Left: the path of $v_3=(a(m),b(m))$ on the conic $\mathcal C$ for $m\in I$ (blue) and $m\in J$ (orange). Right: the position $x^*(m)$ of the central vertex. The star marks the Wu--Deng example.}\label{fig:paths}
\end{figure}

Figure~\ref{fig:members} shows four members of the family, and Figure~\ref{fig:paths} shows how $v_3$ and $v_7$ move. As $m$ runs over $I$, $v_3$ moves along $\mathcal C$ from about $(-0.51,0.76)$ to $v_4$, and $v_7$ moves from the line $v_2v_6$ ($x=-\frac34$) to $v_4$ ($x=3$); at both ends the triangulation degenerates. On $J$, $v_3$ lies on the branch of $\mathcal C$ above $v_2$, between about $(0.12,1.72)$ and $(\frac65,\frac{12}5)$, and $v_7$ stays in $(-\frac34,-\frac35)$.


\subsection{Geometry of the conic}\label{sec:conic}
The conic $\mathcal C$ is a hyperbola: the discriminant of its quadratic part is $-\frac{89}{576}$. Exact computation shows:
\begin{enumerate}
\item $\mathcal C$ passes through the vertices $v_1=(-3,0)$, $v_2=(-\frac34,1)$ and $v_4=(3,0)$;
\item $\mathcal C$ is tangent at $v_2$ to the triangulation edge $v_2v_8$;
\item $\mathcal C$ passes through $(-\frac3{11},\frac{16}{11})=v_2v_{10}\cap v_4v_9$.
\end{enumerate}
These are five linear conditions on a conic, and they determine $\mathcal C$ uniquely.
\begin{remark}[status]
These incidences are exact for the Wu--Deng coordinates. We have \emph{not} established that this description persists when the other vertices move. Our numerical perturbation tracker was unreliable: it locked onto a spurious branch even in the unperturbed control. So condition (3), which uses the non-edges $v_2v_{10}$ and $v_4v_9$, may be a coincidence of these coordinates. A synthetic (projective) characterization of the defect locus remains open.
\end{remark}

\section{The cyclic construction}\label{sec:cyclic}
Finally, we look for a triangulation $\triangle_{LS3}$ of any given polygon $\Pi_n$ with $n\ge 3$ sides such that 
the dimension of $C^1$ cubic spline space over $\triangle_{LS3}$ exceeds the Schumaker lower bound.  
We first treat polygons that contain a point from which all corners can be seen (Theorem~\ref{thm:cyclic}), for example all convex polygons, and then all simple polygons (Corollary~\ref{cor:anypoly}). 
A related construction is due to Qiu~\cite{Qiu26}, who arranges seven-triangle sectors around a central polygon. His examples concern the failure of interpolation at the vertices, and the main ones attain Schumaker's bound; here the dimension itself exceeds the bound.

\subsection{The sector}
\begin{figure}[ht]\centering
\includegraphics[height=0.42\textwidth]{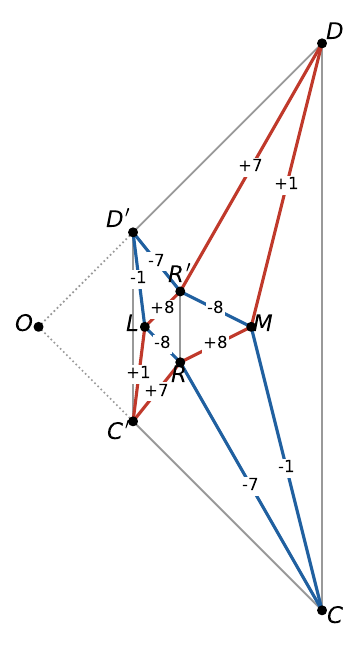}
\caption{The sector pattern and its stress $w$. Grey edges have weight $0$.}\label{fig:sector}
\end{figure}

Let us first introduce a special triangulation called sector.  Let $O=(0,0)$ and
\[ C=(1,-1),\ D=(1,1),\ C'=\tfrac13C,\ D'=\tfrac13D,\ M=(\tfrac34,0),\ L=(\tfrac38,0),\ R=(\tfrac12,-\tfrac18),\ R'=(\tfrac12,\tfrac18). \]
The \emph{sector pattern} consists of the 10 triangles
\[ CDM,\ CMR,\ DR'M,\ MR'R,\ CRC',\ DD'R',\ RLC',\ R'D'L,\ RR'L,\ LD'C', \]
which triangulate the quadrilateral $CDD'C'$; see Figure~\ref{fig:sector}. 
Its sides $CC'$ and $DD'$ lie on the rays $OC$ and $OD$.

The stress in Figure~\ref{fig:sector}, the weights and the loads are explained in Appendix~\ref{sec:stress}.
\begin{lemma}\label{lem:sector}
Assign weights to the 13 interior edges of the pattern and to $CC'$, $DD'$, $C'D'$ so that the sum over the three edges of each triangle is zero (the boundary edge $CD$ counts as $0$), and so that the loads at $R,R',M,L$ vanish. Then the weights are a multiple of
\[ \begin{array}{c|cccccccccccc|cccc}
 & DM&CM&MR&MR'&DR'&CR&C'R&D'R'&LR'&LR&C'L&D'L&RR'&CC'&DD'&C'D'\\\hline
w&1&-1&8&-8&7&-7&7&-7&8&-8&1&-1&0&0&0&0\end{array} \]
The loads of $w$ at the remaining vertices are
\[ C:\ \big(-\tfrac{14}9,\ \tfrac76\,C\big),\qquad D:\ \big(\tfrac{14}9,\ -\tfrac76\,D\big),\qquad C':\ \big(0,\ \tfrac{21}2\,C'\big),\qquad D':\ \big(0,\ -\tfrac{21}2\,D'\big). \]
\end{lemma}
\begin{proof}
All edges at $R,R',M,L$ are interior edges of the pattern, so the loads there are defined by the pattern alone. This is a homogeneous linear system with rational coefficients in 16 unknowns; its solution space has dimension one. It was solved exactly and checked in Lean.
\end{proof}

\subsection{Gluing the sectors}
Let $n\ge3$, and let $\Pi_n$ be a polygon with vertices $C_1,\dots,C_n$ in counterclockwise order and a point $O$, which we take as origin, such that the triangles $OC_iC_{i+1}$ (indices mod $n$) are nondegenerate, positively oriented and tile $\Pi_n$; that is, $O$ lies in the interior of the kernel of $\Pi_n$. Every convex polygon has this property for each interior point $O$. Let $A_i$ be the linear map with $A_iC=C_i$ and $A_iD=C_{i+1}$. The images of the sector pattern under $A_1,\dots,A_n$ fit together along the segments $[C_i,C'_i]$, $C'_i=\frac13C_i$, and triangulate the ring between $\Pi_n$ and $\frac13\Pi_n$. Complete this to a triangulation of $\Pi_n$ by any triangulation $\mathcal F$ of the polygon $\frac13\Pi_n$ that has no further vertices on its boundary. Call the result $\triangle_{LS3}$.

\begin{theorem}\label{thm:cyclic}
The excess of $\triangle_{LS3}$ is one more than the excess of $\mathcal F$:
\[ \dim S^1_3(\triangle_{LS3})-\mathrm{LB}(\triangle_{LS3})=1+\dim S^1_3(\mathcal F)-\mathrm{LB}(\mathcal F). \]
In particular, if $\mathcal F$ has no interior vertices, then $\triangle_{LS3}$ has $V=6n$ vertices and $N=11n-2$ triangles, $\sigma=0$, and
\[ \dim S^1_3(\triangle_{LS3})=13n+2>13n+1=\mathrm{LB}(\triangle_{LS3}). \]
\end{theorem}
\begin{proof}
Let $x$ be a stress on $\triangle_{LS3}$ and $\delta_i=\det A_i>0$ (both $(C,D)$ and $(C_i,C_{i+1})$ are positively oriented). Consider the $i$th sector. Its ten triangles contain only edges of the sector, and all edges at the four vertices $A_iR,A_iR',A_iM,A_iL$, together with their adjacent triangles, belong to the sector. By the rule for linear maps, the conditions on $x$ there are those of Lemma~\ref{lem:sector}. So $x=c_iw$ on the sector for some $c_i$, and $x=0$ on all edges $[C_i,C'_i]$ and $[C'_i,C'_{i+1}]$.

At the vertex $C_{i+1}=A_iD=A_{i+1}C$ two sectors meet. With $\gamma_i=c_i/\delta_i$ the load there is
\[ \gamma_i\big(\tfrac{14}9,-\tfrac76C_{i+1}\big)+\gamma_{i+1}\big(-\tfrac{14}9,\tfrac76C_{i+1}\big), \]
so it vanishes iff $\gamma_{i+1}=\gamma_i$. Hence $\gamma_1=\dots=\gamma_n=\gamma$. At $C'_{i+1}$ the two sectors then contribute $(0,-\frac{21}2\gamma C'_{i+1})$ and $(0,\frac{21}2\gamma C'_{i+1})$, which cancel. So the restriction of $x$ to the interior edges of $\mathcal F$ satisfies~\eqref{eq:stress} on $\mathcal F$. Conversely, any $\gamma\in\mathbb R$ and any stress on $\mathcal F$ give a stress on $\triangle_{LS3}$. Therefore $\dim\Sigma(\triangle_{LS3})=1+\dim\Sigma(\mathcal F)$.

It remains to compare $\sigma$. The vertices $A_iR,A_iR'$ have degree 5, and $C'_i$ has degree at least 7, so they are not singular. The vertices $A_iM$ and $A_iL$ have degree 4. If one of them were singular, its four edges would carry a stress, which contradicts Lemma~\ref{lem:sector}. So $\sigma(\triangle_{LS3})=\sigma(\mathcal F)$, and the first claim follows from Proposition~\ref{prop:stress}. If $\mathcal F$ has no interior vertices, it is built from one triangle by attaching triangles along single edges. Each step adds $3$ to both $\dim S^1_3$ and $\mathrm{LB}$, so the excess of $\mathcal F$ is $0$. The counts are $V=n+5n$, $N=10n+(n-2)$, $E_I=16n-3$, and $3V+N-E_I=13n+1$.
\end{proof}

\begin{corollary}\label{cor:k}
Let $\Pi_n$ be a polygon with $n\ge3$ vertices whose kernel has nonempty interior, and $k\ge1$. There is a triangulation of $\Pi_n$ without singular vertices and without chords, whose only boundary vertices are the corners of $\Pi_n$, such that $\dim S^1_3=\mathrm{LB}+k$. It has $(5k+1)n$ vertices.
\end{corollary}
\begin{proof}
Apply the theorem $k$ times, using in each step the polygon $\frac13\Pi_n$ of the previous step as the new outer polygon, with the same centre $O$ (for convex $\Pi_n$ any interior point of the new polygon may be used as its centre). The corner $C_i$ is joined only to $C_{i\pm1}$ by boundary edges and to $C'_i$ and the points $M,R,R'$ of its two sectors, so there is no chord.
\end{proof}

Corollary~\ref{cor:k} should not be overrated. Since stresses extend by zero, any triangulation that contains $k$ counterexamples as subdiscs with disjoint sets of interior edges has excess at least $k$. The point of the corollary is only that the domain and its boundary stay as simple as possible.

\begin{proposition}[Minimality]
Let $\mathcal F$ have no interior vertices. Then no triangulated disc formed by a proper subset of the triangles of $\triangle_{LS3}$ is a counterexample.
\end{proposition}
\begin{proof}
A stress on a subdisc $\triangle'$, extended by zero, is a multiple of the stress of $\triangle_{LS3}$. If it is not zero, its support contains an edge of every triangle of every sector, and these edges are interior edges of $\triangle'$. So $\triangle'$ contains all sectors. A disc that contains the ring also contains $\mathcal F$, so $\triangle'=\triangle_{LS3}$.
\end{proof}

\begin{corollary}\label{cor:anypoly}
Every simple polygon $\Pi_n$ with $n\ge3$ sides has a triangulation $\triangle_{LS3}$ with
\[ \dim S^1_3(\triangle_{LS3})>\mathrm{LB}(\triangle_{LS3}) . \]
It has $n+18$ vertices and $n+34$ triangles, and no vertices on the boundary other than the corners.
\end{corollary}
\begin{proof}
Put a small copy of the triangulation of a triangle given by Theorem~\ref{thm:cyclic} (the case $n=3$ in Section~\ref{sec:cyclic-examples}) inside $\Pi_n$, and triangulate the region between them without new vertices; this takes $n+3$ triangles. The copy has excess 1 and $\sigma=0$, so it has a nonzero stress $x$. Extended by zero, $x$ is a stress of the whole triangulation. Suppose that $x$ is a combination of the stresses of singular vertices. These have disjoint supports, and each of them is nonzero on all four edges at its vertex (Appendix~\ref{sec:stress}). The interior vertices of the copy are not singular, so the singular vertices are among its three corners. But at each corner $x$ is zero on the two sides of the copy, so all coefficients are zero and $x=0$, a contradiction. Hence the dimension exceeds the lower bound.
\end{proof}

\subsection{Examples}\label{sec:cyclic-examples}
\textbf{The case $n=3$.} Take the triangle with corners $(-96,-48)$, $(96,-48)$, $(0,96)$ and $O=(0,0)$. The construction gives the 15 interior vertices
\begin{gather*}
(-32,-16),\ (32,-16),\ (0,32),\ (0,-36),\ (36,18),\ (-36,18),\ (0,-18),\ (18,9),\ (-18,9),\\
(-12,-24),\ (12,-24),\ (30,3),\ (18,21),\ (-18,21),\ (-30,3).
\end{gather*}
This triangulation has 18 vertices and 31 triangles, with $V_I=15$, $E_I=45$ and $\sigma=0$, so $\mathrm{LB}=10+135-105=40$, while $\dim S^1_3=41$. If the vertex $(12,-24)$ is moved to $(12.1,-24)$, the dimension drops to 40.

\begin{figure}[ht]\centering
\includegraphics[width=\textwidth]{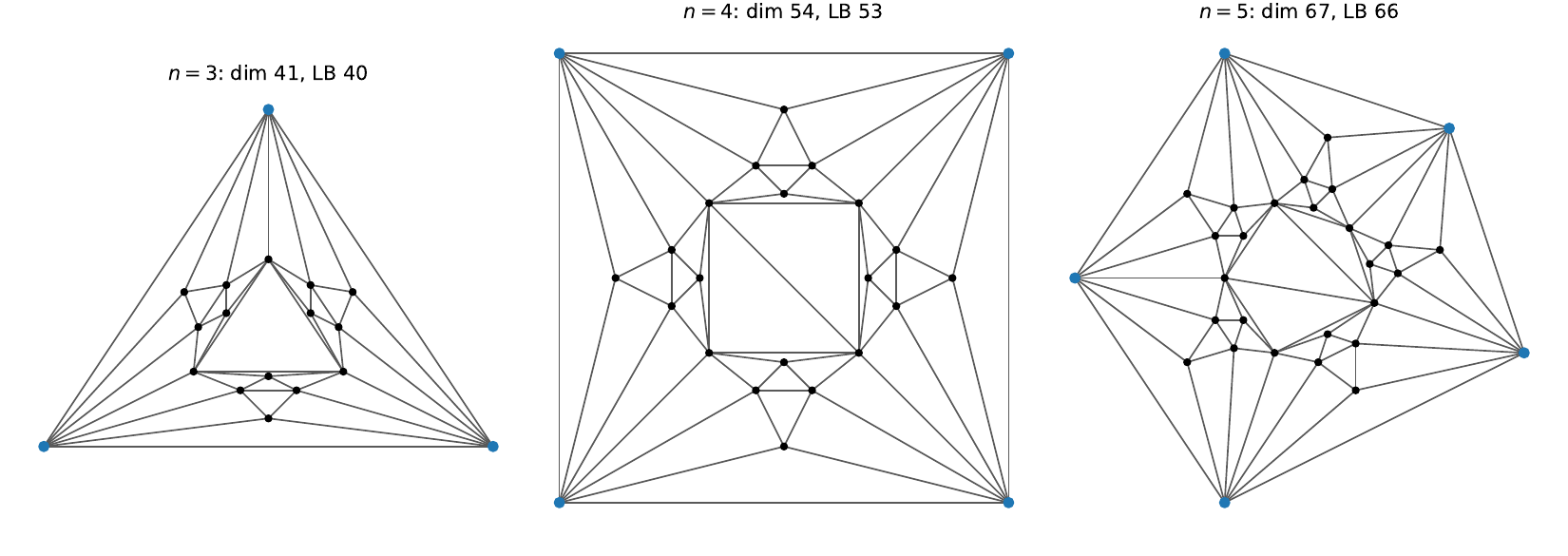}
\caption{The cyclic construction for $n=3$ (a triangle), $n=4$ (a square) and $n=5$ (an irregular pentagon).}\label{fig:cyclic}
\end{figure}

\begin{figure}[ht]\centering
\includegraphics[width=0.45\textwidth]{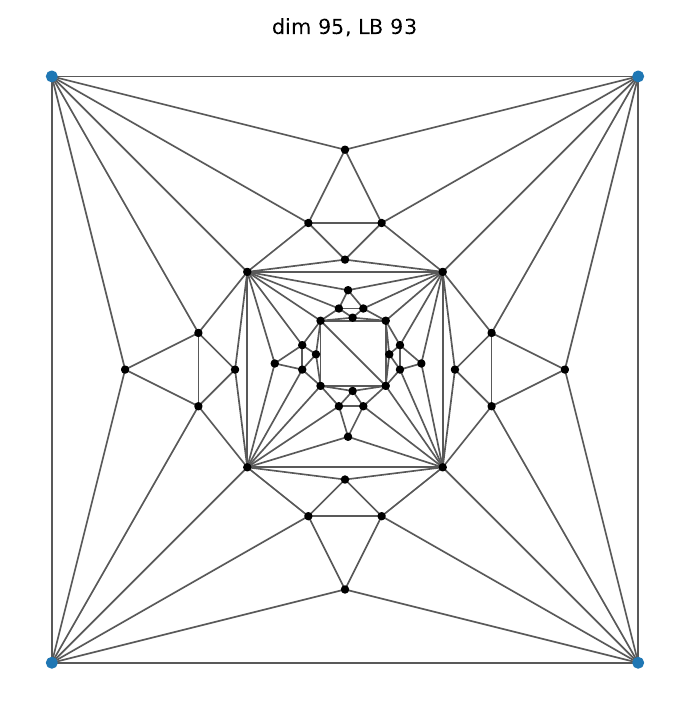}
\caption{Two nested copies of the construction in a square, with a shifted inner centre. The dimension exceeds the lower bound by 2.}\label{fig:nested}
\end{figure}

Figure~\ref{fig:cyclic} shows this example together with the cases $n=4$ and $n=5$. Figure~\ref{fig:nested} shows a nested example, and Table~\ref{tab:cyclic} lists the dimensions. 

\textbf{The case $n=4$.} For the square with corners $(\pm24,\pm24)$ the vertices are
\[ (\pm24,\pm24),\ (\pm8,\pm8),\ (\pm18,0),\ (0,\pm18),\ (\pm9,0),\ (0,\pm9),\ (\pm12,\pm3),\ (\pm3,\pm12). \]
This example has 24 vertices and 42 triangles. The combinatorial type alone does not force the jump: if the vertex $(12,-3)$ is moved to $(12.01,-3)$, the dimension drops to $53=\mathrm{LB}$.


\begin{table}[ht]\centering\small
\begin{tabular}{lcccccccc}\toprule
Domain & $V$ & $N$ & $V_I$ & $E_I$ & $\sigma$ & LB & $\dim S^1_3$ & excess\\\midrule
triangle, $n=3$ &18&31&15&45&0&40&41&1\\
square & 24&42&20&61&0&53&54&1\\
irregular quadrilateral &24&42&20&61&0&53&54&1\\
irregular pentagon &30&53&25&77&0&66&67&1\\
nonconvex hexagon &36&64&30&93&0&79&80&1\\
triangle, Potu's example &18&31&15&45&0&40&41&1\\
square, 2 nested copies, shifted centre &44&82&40&121&0&93&95&2\\
triangle, 3 nested copies &48&91&45&135&0&100&103&3\\
hexagon, 3 nested copies, shifted centres$^*$ &96&184&90&273&0&199&202&3\\\midrule
square, one vertex moved by $\frac1{100}$ &24&42&20&61&0&53&53&0\\\midrule
$\triangle_{LS}$ (Section~\ref{sec:t16}) &11&16&7&22&0&27&28&1\\\bottomrule
\end{tabular}
\caption{Exact dimensions for the cyclic construction, and for the example of Section~\ref{sec:t16}. $^*$Corners $(\pm48,0)$, $(\pm24,\pm40)$; centres $(0,0)$, $(1,1)$, $(0,1)$. The pattern parameters are $(\frac34,\frac12,\frac18)$ except in the row for Potu's example, which uses $(\frac34,\frac7{12},\frac1{12})$.}\label{tab:cyclic}
\end{table}

\begin{remark}[Three free parameters]\label{rem:tab}
The pattern need not be fixed. Let $M=(t,0)$, $R=(a,-b)$, $R'=(a,b)$, $C'=sC$, $D'=sD$, $L=(u,0)$ with
\[ s=\frac{3tb}{t(b+2)-2(a-b)},\qquad u=\frac{3t(a-b)}{4t(1-b)-(a-b)} . \]
Whenever the ten triangles are nondegenerate and positively oriented, the pattern carries a nonzero stress, antisymmetric under $y\mapsto-y$, whose loads at $C,D$ are $\pm(\kappa,\mu C)$, $\mp(\kappa,\mu D)$ and similarly at $C',D'$; this is an identity in $\mathbb Q(t,a,b)$. So the gluing in the proof of Theorem~\ref{thm:cyclic} works and gives $\dim S^1_3\ge\mathrm{LB}+1$ whenever the degree-4 vertices $M,L$ are not singular. We used $(t,a,b)=(\frac34,\frac12,\frac18)$. For $n=3$, $O$ the centroid and $(t,a,b)=(\frac34,\frac7{12},\frac1{12})$ we get Potu's triangulation, up to an affine map (for each of the six ways of matching the corners). So his example is not isolated: it can be deformed by $(t,a,b)$, by moving $O$, and by moving the corners. Modulo projective maps these deformations are not trivial; numerically, at Potu's configuration, the tangents of $(t,a,b)$ and of the motion of $O$ together with the 8 infinitesimal projective motions span a space of dimension $13$, so at least $5$ parameters survive modulo projective maps.
\end{remark}

\section*{Use of AI tools}
The authors used Claude (Anthropic), through the Claude Code tool, and Valfinity's Valor agent, designed by Jayant Parashar, in this work. 
The main algebraic steps of the proofs were verified in Lean~4. The authors take full 
responsibility for the content of the paper.

\appendix
\section{Edge weights}\label{sec:stress}
This appendix defines the edge weights used in the proofs. A stress is a linear relation among the $C^1$ smoothness conditions: each independent relation raises the dimension by one. We follow Qiu~\cite{Qiu26}; for $C^1$ quadratics such methods go back to Whiteley, see~\cite{Whi91} and the survey~\cite{NSW21}.

Write $[a,b,c]=\det(b-a,c-a)$. Let $e=[v,w]$ be an interior edge, $p$ the opposite vertex on the left of $v\to w$ and $q$ the one on the right, and put
\begin{equation}\label{eq:K}
K_{vw}=\frac{[w,p,q]}{[v,w,p]\,[v,q,w]} .
\end{equation}
Both factors in the denominator are positive; they are twice the areas of the two triangles at $e$. In general $K_{vw}\ne K_{wv}$. A \emph{stress} on $\triangle$ is a weight $x_e\in\mathbb R$ on every interior edge such that
\begin{equation}\label{eq:stress}
\sum_{e\subset T}x_e=0\ \text{ for every triangle }T,\qquad
\sum_{w}x_{vw}K_{vw}\,(1,\,w-v)=(0,0)\ \text{ for every vertex }v .
\end{equation}
The first sum is over the interior edges of $T$, the second over the interior edges at $v$. Boundary vertices are included. The vector $\sum_w x_{vw}K_{vw}(1,w-v)\in\mathbb R\times\mathbb R^2$ is the \emph{load} of $x$ at $v$. Let $\Sigma(\triangle)$ be the space of stresses.

\begin{proposition}[{Qiu~\cite[(2.4) and (2.6)]{Qiu26}}]\label{prop:stress}
For a triangulation of a simply connected polygonal domain,
\[ \dim S^1_3(\triangle)=3V+N-E_I+\dim\Sigma(\triangle)=\mathrm{LB}(\triangle)-\sigma+\dim\Sigma(\triangle). \]
\end{proposition}
\begin{proof}
Let $s\in S^1_3$ have value $f_v$ and gradient $g_v$ at each vertex, and let $c_T$ be the central Bernstein coefficient of $s$ on $T$. These $3V+N$ numbers determine $s$: the Bernstein coefficient next to $v$ on the edge $[v,w]$ is $c_{vw}=f_v+\frac13g_v\cdot(w-v)$. Conversely, for arbitrary data the resulting piecewise cubic is continuous, and of the three $C^1$ conditions across an edge $[v,w]$ the two outer ones hold because both sides have the same gradient at $v$ and at $w$. The middle one reads
\[ [v,w,p]\,c_{T_q}=[q,w,p]\,c_{vw}+[v,q,p]\,c_{wv}+[v,w,q]\,c_{T_p}, \]
where $T_p,T_q$ are the two triangles at the edge. Dividing by $[v,w,p]\,[v,q,w]>0$ and using $[q,w,p]=[w,p,q]$ gives
\[ \frac{c_{T_p}}{[v,w,p]}+\frac{c_{T_q}}{[v,q,w]}=K_{vw}c_{vw}+K_{wv}c_{wv}. \]
So $S^1_3$ is the kernel of an $E_I\times(3V+N)$ matrix. A vector $x$ is in the left kernel iff the coefficients of $c_T$, $f_v$ and $g_v$ in $\sum_e x_e(\cdots)$ vanish. After cancelling the common factor $1/(2\,\mathrm{area}\,T)$ in the column of $c_T$, and combining the columns of $f_v$ and $g_v$, these are the conditions~\eqref{eq:stress}. This proves the first equality. The second follows from Euler's formula.
\end{proof}
A singular vertex $v$ carries a stress supported on its four edges. Indeed, if $w$ is a neighbour of $v$, the two vertices $p,q$ opposite to the edge $vw$ lie on the other line through $v$, so the numerator $[v,p,q]$ of $K_{wv}$ is zero, and the loads at the neighbours vanish whatever the weights are. The triangle conditions say that the weights alternate, $x,-x,x,-x$, and then the load at $v$ vanishes as well. This is the classical extra spline on a singular cell, and also follows from $\dim S^1_3=16=\mathrm{LB}$ for that cell, Proposition~\ref{prop:stress} and the extension by zero described below. Two singular vertices are never adjacent: if $u,v$ were, both vertices opposite to the edge $uv$ would lie on the second line through $u$ and on the second line through $v$, which meet in at most one point. So these $\sigma$ stresses have disjoint supports and are linearly independent. Hence $\dim S^1_3-\mathrm{LB}=\dim\Sigma-\sigma\ge0$, and we call this number the \emph{excess}. Two consequences of the definition are used below.
\begin{itemize}
\item \emph{Linear maps.} Under an invertible linear map $A$ with $\delta=\det A>0$, $K$ is multiplied by $1/\delta$. So a load $(\kappa,g)$ becomes $\delta^{-1}(\kappa,Ag)$.
\item \emph{Subcomplexes.} If $\triangle'\subset\triangle$ is a triangulated disc, then a stress on $\triangle'$, extended by zero, is a stress on $\triangle$.
\end{itemize}

\end{document}